\documentclass[11pt]{article}
\usepackage[T1]{fontenc}
\usepackage{lmodern}
\usepackage{amsmath,amssymb,amsthm,mathtools}
\usepackage{setspace,etoolbox,needspace,booktabs,float}
\usepackage[expansion=false]{microtype}
\usepackage[left=25mm,right=25mm,top=25mm,bottom=25mm,headheight=15pt]{geometry}
\usepackage[hidelinks]{hyperref}
\hypersetup{pdftitle={On three-uniform families with bounded edge unions},
 pdfkeywords={extremal set theory, edge unions, matching number, shifted families}}
\numberwithin{equation}{section}
\newtheorem{theorem}{Theorem}[section]
\newtheorem{corollary}[theorem]{Corollary}
\newtheorem{conjecture}[theorem]{Conjecture}
\newtheorem{lemma}[theorem]{Lemma}
\theoremstyle{definition}
\newtheorem{definition}{Definition}[section]
\newtheorem{problem}[theorem]{Problem}
\theoremstyle{plain}
\newcommand{\F}{\mathcal F}
\newcommand{\Hh}{\mathcal H}
\newcommand{\Erdos}{Erd\H{o}s}
\newcommand{\caseheading}[2]{\par\medskip\noindent\textbf{Case #1.} \textit{#2}\enspace}
\title{On three-uniform families with bounded edge unions}
\author{Mingyang Guo\thanks{School of Mathematics and Statistics, Zhengzhou University, Zhengzhou, Henan, China}, Hongliang Lu\thanks{School of Mathematics and Statistics, Xi'an Jiaotong University, Xi'an, Shaanxi, China.} ~and Xuechun Zhang\thanks{School of Mathematics, Xi'an University of Technology, Xi'an, Shaanxi, China.}}
\date{}

\begin{document}
\maketitle
\begin{abstract}
Let $m(n,3,s,q)$ denote the maximum number of edges in a $3$-graph on $n$ vertices in which any $s$ edges cover at most $q$ vertices. We determine $m(n,3,s,q)$ for $s\geq 4$, $2s+2\le q<3s-1$ and $n>q$. Together with the known results for $q\le 2s+1$ and $q=3s-1$, this resolves a problem posed by Frankl and Kupavskii for $3$-graphs.
\end{abstract}

\section{Introduction}

Let $[n]=\{1,\ldots,n\}$ and let $\binom Xk$ denote the family of all $k$-subsets of $X$. A $k$-uniform hypergraph, or $k$-graph, on $[n]$ is a family $\F\subseteq\binom{[n]}k$. Let $\nu(\F)$ denote the matching number of $\F$, that is, the maximum number of pairwise disjoint members of $\F$.

Let $n,k,s,q$ be integers with $n>q\ge k\ge2$, $s\ge2$ and $q<ks$.
The following two definitions are due to Frankl and Kupavskii~\cite{FK}.
A $k$-graph $\F$ has \emph{property $U(s,q)$} if
$|F_1\cup\cdots\cup F_s|\le q$ for any $s$ members
$F_1,\ldots,F_s$ of $\F$, not necessarily distinct.
Let $m(n,k,s,q)$ denote the maximum of $|\F|$ over all
$k$-graphs $\F$ on $[n]$ with property $U(s,q)$.
If $s=2$, then $\F$ has property $U(2,q)$ if and only if
$|F\cap F'|\ge 2k-q$ for all $F,F'\in\F$. In particular, for
$q=2k-1$ the \Erdos--Ko--Rado theorem~\cite{EKR} gives
$m(n,k,2,2k-1)=\binom{n-1}{k-1}$. The Complete Intersection Theorem
of Ahlswede and Khachatrian~\cite{AK} determines $m(n,k,2,q)$ for
all $k\le q<2k$.

If $q=ks-1$, then $\F$ has property $U(s,q)$ if and only if
$\nu(\F)\le s-1$. In 1965, Erd\H os \cite{E} proposed the following conjecture.

\begin{conjecture}[\Erdos~\cite{E}]
Let $n,k,s$ be positive integers with $k,s\ge2$ and $n\ge ks$.
Let $\F\subseteq\binom{[n]}k$ with $\nu(\F)\le s-1$. Then
\begin{equation}\label{eq:emc-general}
 |\F|\le\max\left\{
 \binom nk-\binom{n-s+1}k,\ \binom{ks-1}k
 \right\}.
\end{equation}
\end{conjecture}

The two terms on the right-hand side of \eqref{eq:emc-general}
are the sizes of the family of all $k$-subsets of $[n]$
intersecting $[s-1]$ and the family $\binom{[ks-1]}k$,
respectively. Both families have matching number $s-1$.
For progress on the \Erdos{} Matching Conjecture,
see~\cite{AFHRRS,BDE,CSW,EG,F87,F13,F17,FKM,FLMW,FLM,HLS,IK,K68,KK}.

For $k=3$, Frankl, R\"odl and Ruci\'nski~\cite{FRR} proved the
conjecture for $n\ge4s$. \L uczak and Mieczkowska~\cite{LM}
proved it for all sufficiently large $n$ and determined the
extremal families. Frankl~\cite{Frankl} settled the case $k=3$. For a shorter proof for $s\ge34$,
see Frankl, R\"odl and Ruci\'nski~\cite{FRRshort}.

Frankl and Kupavskii~\cite{FK} proposed a conjecture that unifies
the Complete Intersection Theorem and the \Erdos{} Matching Conjecture.

\begin{definition}\label{def:families}
For each $i\in[k]$ with $q-(k-i)s\ge i$, let $\F_i$ denote the
family of all $k$-subsets of $[n]$ containing at least $i$ elements
of $[q-(k-i)s]$.
\end{definition}

Any $s$ members of $\F_i$ cover at most $(k-i)s$ vertices outside
$[q-(k-i)s]$. Thus each $\F_i$ has property $U(s,q)$.

\begin{conjecture}[{Frankl and Kupavskii~\cite{FK}}]
\label{conj:FK}
Let $n,k,s,q$ be integers with $n>q\ge k\ge2$, $s\ge2$ and $q<ks$.
Then $m(n,k,s,q)=\max\{|\F_i|:i\in[k],\,q-(k-i)s\ge i\}$.
\end{conjecture}

Frankl and Kupavskii~\cite{FK} settled the case $k=2$ and proved
Conjecture~\ref{conj:FK} for fixed $k,s,q$ and all sufficiently
large $n$. By applying a theorem of Frankl and Wang~\cite[Theorem~1.5]{FW} to the complements of the edges, one can see that $m(n,k,s,q)=\binom qk$ whenever $s\ge3$ and $k\ge (5(n-q)/2)^{1/(s-1)}(q-k)$.

We now turn to the following problem proposed by Frankl and Kupavskii~\cite[Section~4]{FK} for $3$-graphs.

\begin{problem}[{Frankl and Kupavskii~\cite{FK}}]
\label{prob:FK}
Determine $m(n,3,s,q)$ for all $s\geq s_0$ and all
integers $n,q$ with $n>q\ge3$ and $q<3s$.
\end{problem}

Frankl and Kupavskii~\cite{FK} determined $m(n,3,s,q)$ for $q\le2s$. Later, Xiang and Zou~\cite {XZ}, and independently Lu and Zhang~\cite{LZ}, settled the case $q=2s+1$. The case $q=3s-1$ follows from the $k=3$ case of the Erd\H os matching conjecture, proved by Frankl~\cite{Frankl}.

For $2s+2\le q<3s-1$, let $t=q-2s$. Then $\F_1$ consists of all
triples intersecting $[t]$, $\F_2$ consists of all triples containing
at least two vertices of $[s+t]$, and $\F_3=\binom{[q]}3$.
Xiang and Zou~\cite[Theorem~4.1]{XZ} proved that $m(n,3,s,q)=\max\{|\F_1|,|\F_2|,|\F_3|\}$ when $s\ge4t+8$.
Our main result removes this restriction on $s$.

\begin{theorem}\label{thm:main}
Let $n,s,q$ be integers with $s\ge4$, $2s+2\le q<3s-1$ and $n>q$. Then
\begin{equation}\label{eq:main}
\begin{aligned}
 m(n,3,s,q)&=\max\{|\F_1|,|\F_2|,|\F_3|\}.
\end{aligned}
\end{equation}
\end{theorem}

Together with the known results for $q\le2s+1$ and $q=3s-1$, Theorem~\ref{thm:main}
answers Problem~\ref{prob:FK} of Frankl and Kupavskii for every $s\ge2$.
\begin{corollary}
    Conjecture~\ref{conj:FK} holds for $k=3$.
\end{corollary}

\section{Preliminaries}\label{sec:prelim}

For $X\subseteq[n]$,
let $\F-X$ denote the family of all members of $\F$ disjoint from $X$. For real $y$, let $\binom yk$
denote the polynomial $y(y-1)\cdots(y-k+1)/k!$.

We shall use the following result of Frankl~\cite{Frankl} on the \Erdos~Matching Conjecture.
\begin{theorem}[Frankl~\cite{Frankl}]\label{thm:emc}
Let $r$ be a nonnegative integer and let $n\ge3r+2$. If
$\Hh\subseteq\binom{[n]}3$ and $\nu(\Hh)\le r$, then
\begin{equation}\label{eq:emc}
 |\Hh|\le\max\left\{\binom n3-\binom{n-r}3,\ \binom{3r+2}3\right\}.
\end{equation}
\end{theorem}

For $a_1<\cdots<a_k$, let $(a_1,\ldots,a_k)$ denote
$\{a_1,\ldots,a_k\}$. A family $\F\subseteq\binom{[n]}k$ is
\emph{shifted} if, whenever $(a_1,\ldots,a_k)\in\F$ and
$1\le b_1<\cdots<b_k$ with $b_i\le a_i$ for all $i\in[k]$, we have
$(b_1,\ldots,b_k)\in\F$.

The following result of Frankl~\cite{F87}
(see also~\cite{FK} and Lu and Zhang~\cite[Lemma~2.3]{LZ})
allows us to restrict our attention to shifted families.

\begin{lemma}\label{lem:shifting}
If $\F\subseteq\binom{[n]}k$ has property $U(s,q)$, then there exists
a shifted family $\F'\subseteq\binom{[n]}k$ with property $U(s,q)$
such that $|\F'|=|\F|$.
\end{lemma}

Suppose that pairwise disjoint members of a shifted family avoid
$[i]$ and cover $m$ vertices. We may assume that their union is
$[i+m]\setminus[i]$. Indeed, mapping the covered vertices in
increasing order onto this interval preserves disjointness and
does not increase any vertex label.

The next lemma follows from the proof of \cite[Lemma~2.1]{LZ}.
\begin{lemma}\label{lem:shiftedgraph}
Let $G$ be a shifted graph on $[n]$ with $\nu(G)=\mu$. Then
$\{r+1,2\mu+2-r\}\notin G$ for some $0\le r\le\mu$.
For each such $r$, all edges of $G$ not intersecting $[r]$ are
contained in $[2\mu+1-r]\setminus[r]$.
\end{lemma}
\begin{proof}
The $\mu+1$ pairs $\{r+1,2\mu+2-r\}$, $0\le r\le\mu$, are pairwise
disjoint. Hence at least one of them is missing from $G$.
For any such $r$, an edge $\{u,v\}\in G$ with $r<u<v$ and
$v\ge2\mu+2-r$ would imply $\{r+1,2\mu+2-r\}\in G$ by
shiftedness, a contradiction.
\end{proof}

\Needspace{6\baselineskip}
Using the convexity argument in the proof of
\cite[Theorem~12]{FK}, we obtain the following lemma.

\begin{lemma}\label{lem:missing}
Let $2\le t\le s-2$ and $n>q=2s+t$. Let $\F\subseteq\binom{[n]}3$
be shifted. If $(1,i+1,2s+2t+2-i)\notin\F$ for some
$2t+1\le i\le s+t$, then $|\F|\le\max\{|\F_2|,|\F_3|\}$.
\end{lemma}
\begin{proof}
Let $(a,b,c)\in\F$ with $c\ge2s+2t+2-i$. If $b\ge i+1$, then
$(1,i+1,2s+2t+2-i)\in\F$ by shiftedness. Hence $a<b\le i$.
Counting the triples according as $c\le2s+2t+1-i$ or
$c>2s+2t+1-i$, we obtain
\begin{equation}\label{eq:Rx}
 |\F|\le\binom{2s+2t+1-i}3+(n-2s-2t-1+i)\binom i2 .
\end{equation}
Let $R_n(i)$ denote the right side of \eqref{eq:Rx}. Since
$R_n(i-1)+R_n(i+1)-2R_n(i)=n+2i-2>0$, the maximum of $R_n(i)$
on $2t+1\le i\le s+t$ is attained at one of the endpoints.
We have $R_n(s+t)=|\F_2|$ and
$R_n(2t+1)=\binom{2s}3+(n-2s)\binom{2t+1}2$.

It remains to show that $R_n(2t+1)\le\max\{|\F_2|,|\F_3|\}$.
The slopes of $R_n(2t+1)$ and $R_n(s+t)$ as functions of $n$
are $\binom{2t+1}2$ and $\binom{s+t}2$, respectively. Let $n_0=(10s-2)/3-t$. We have
\begin{equation}\label{eq:compare}
\begin{aligned}
 6\bigl(|\F_3|-R_{n_0}(s+t)\bigr)
 &=t\bigl[s(s-1)+8st+2(t-1)(3t+1)\bigr]\ge0,\\
 6\bigl(R_{n_0}(s+t)-R_{n_0}(2t+1)\bigr)
 &=t(s-t-1)(11s-7t-8)\ge0.
\end{aligned}
\end{equation}
If $n\le n_0$, then $R_n(2t+1)\le R_{n_0}(2t+1)\le|\F_3|$.
If $n\ge n_0$, then $R_n(2t+1)\le R_n(s+t)=|\F_2|$ since
$\binom{2t+1}2\le\binom{s+t}2$.
\end{proof}

\Needspace{10\baselineskip}
\section{Reduction to a link graph}\label{sec:link}

Let $n,s,q$ be as in Theorem~\ref{thm:main} and let $t=q-2s$. Let $\F\subseteq\binom{[n]}3$ have property $U(s,q)$.
By Lemma~\ref{lem:shifting}, we may assume that $\F$ is shifted. Since $q<3s$, we have
$\nu(\F)\le s-1$.
If $\F\subseteq\F_3$, there is nothing to prove. If $\nu(\F)\le t$, then, since $3t+2\le q<n$, Theorem~\ref{thm:emc} implies
$|\F|\le\max\left\{|\F_1|,\binom{3t+2}3\right\}\le\max\{|\F_1|,|\F_3|\}$.
Hence we may assume that
\begin{equation}\label{eq:nontrivial}
 \F\not\subseteq\F_3,\qquad
 t+1\le\nu(\F)\le s-1.
\end{equation}

Let $G$ be the graph on $[q]$ in which a pair $e$ is an edge if and
only if $e\cup\{q+1\}\in\F$. Since $\F$ is shifted, so is $G$.
Moreover, $\F$ contains a triple intersecting $[n]\setminus[q]$, so
$(1,2,q+1)\in\F$ and $\{1,2\}\in G$.

For every $e\in G$ and $v\in[q+1]\setminus e$, we have
$e\cup\{v\}\in\F$ by shiftedness. This allows us to use the union
condition for a collection of triples of $\F$ and pairs of $G$.

\begin{lemma}\label{lem:mixed}
Let $0\le b\le s$. If $I$ is the union of $b$ triples of
$\F\cap\F_3$ and at most $s-b$ edges of $G$, then
\begin{equation}\label{eq:mixed}
 |I|\le s+t+b.
\end{equation}
\end{lemma}
\begin{proof}
Suppose that $|I|\ge s+t+b+1$. Since $G$ is
nonempty, we may add edges of $G$, allowing repetitions, until
there are $s-b$ pairs. At most $(q+1)-(s+t+b+1)=s-b$ vertices of
$[q+1]$ remain uncovered. Assign each of these vertices to a
different one of the $s-b$ pairs and add it to that pair. Add $q+1$
to each of the remaining pairs. By the observation above, the
resulting $s-b$ triples belong to $\F$. Together with the original
$b$ triples they cover $[q+1]$, contrary to property $U(s,q)$.
\end{proof}

\begin{lemma}\label{lem:highmu}
If $\nu(G-\{1\})\ge t$, then $|\F|\le\max\{|\F_2|,|\F_3|\}$.
\end{lemma}
\begin{proof}
Since $G$ is shifted, there are $t$ disjoint edges of $G$ whose
union is $[2t+1]\setminus\{1\}$. To cover the remaining vertices
of $[2s+1]$, we consider the following $s-t$ triples.
\begin{equation}\label{eq:testtriples}
 (1,i+1,2s+2t+2-i),\qquad 2t+1\le i\le s+t .
\end{equation}
The last $s-t-1$ triples in \eqref{eq:testtriples} also occur
in the proof of \cite[Theorem~21]{FK}. As $i$ increases, the second vertex runs from $2t+2$ to $s+t+1$
and the third from $2s+1$ down to $s+t+2$. Thus the last two
vertices of the triples in \eqref{eq:testtriples} partition
$[2s+1]\setminus[2t+1]$ into pairs.

If all the triples in \eqref{eq:testtriples} belonged to $\F$,
they would belong to
$\F\cap\F_3$ since $2s+1\le q$. Together with the $t$ edges of $G$
they would cover $[2s+1]$. On the other hand, Lemma~\ref{lem:mixed}
with $b=s-t$ gives an upper bound of $s+t+(s-t)=2s$ on the size
of their union. Thus at least one of the triples in
\eqref{eq:testtriples} is missing from $\F$. The assertion follows
from Lemma~\ref{lem:missing}.
\end{proof}

Let $\mu=\nu(G)$. By Lemma~\ref{lem:highmu}, we may assume that
$\nu(G-\{1\})\le t-1$. Since at most one edge of a matching contains
$1$ and $G$ is nonempty, we have $1\le\mu\le t$.

We next bound $|G|$ in terms of $\mu$. A matching of size $\mu$
contains an edge disjoint from $[\mu-1]$. Since $G$ is shifted,
$\{\mu,\mu+1\}\in G$. For $1\le i\le\mu$, let $d_i$ denote the
largest neighbour of $i$ in $G$. By shiftedness,
$\{i,\mu+1\}\in G$ and hence $d_i\ge\mu+1$ for all $i\in[\mu]$.
Moreover, if $1\le i<j\le\mu$, then $\{j,d_j\}\in G$ implies
$\{i,d_j\}\in G$. It follows that
$d_1\ge\cdots\ge d_\mu>\mu$.
The edges with smaller endpoint $i$ are precisely the pairs
$\{i,v\}$ with $i<v\le d_i$. Thus there are $d_i-i$ such edges.

\Needspace{8\baselineskip}
\begin{lemma}\label{lem:graphcap}
For $1\le i\le\mu$, we have
\begin{equation}\label{eq:prefix}
 \sum_{j=1}^{i}d_j\le i(s+2t+1-i).
\end{equation}
Consequently,
\begin{equation}\label{eq:Bcap}
 |G|\le\max\left\{\binom{2\mu+1}2,\
            \mu(s+2t)-\frac{3\mu^2-\mu}{2}\right\}.
\end{equation}
\end{lemma}
\begin{proof}
We prove \eqref{eq:prefix} by induction on $i$. By
\eqref{eq:nontrivial}, fix $t+1$ disjoint triples of $\F$.

For $i=1$, suppose that $d_1\ge s+2t+1$. At most one of the fixed
triples contains $1$. Since $\F$ is shifted and $3t+1\le q$, we may
choose $t$ disjoint triples of $\F\cap\F_3$ whose union is
$[3t+1]\setminus\{1\}$. By our assumption on $d_1$, the $s-t$ pairs
$\{1,v\}$ with $3t+2\le v\le s+2t+1$ belong to $G$. Together with
these $t$ triples they cover $[s+2t+1]$, contrary to
Lemma~\ref{lem:mixed} with $b=t$. Hence $d_1\le s+2t$.

Let $2\le i\le\mu$ and assume \eqref{eq:prefix} for all smaller
positive integers. Since $d_j\le d_1$ for $j\in[i]$, we need only
consider the case $d_1\ge s+2t+2-i$.

Let $k=t+1-i$. Among the $t+1$ fixed triples, there are at most
$i$ intersecting $[i]$. Thus at least $k$ are disjoint from $[i]$.
As in the case $i=1$, since $i+3k\le3t+1\le q$, we may choose $k$
disjoint triples of $\F\cap\F_3$ whose union is $[i+3k]\setminus[i]$.

Let $m=2i+3k$. We claim that $d_j\le m-j$ for some $j\in[i]$.
Otherwise the $i$ pairs $\{j,m+1-j\}$, $j\in[i]$, are edges of $G$.
They match $[i]$ to $[m]\setminus[i+3k]$ and together with the $k$
triples cover $[m]$. Since $d_1\ge s+2t+2-i=s+t+k+1$, we may add
the $s-t-1$ edges $\{1,v\}$ with $m<v\le s+t+k+1$. We now have
$k$ triples and $i+s-t-1=s-k$ edges of $G$ covering $s+t+k+1$
vertices, contrary to Lemma~\ref{lem:mixed} with $b=k$.

For this $j$ we have $d_j\le m-j=3t+3-i-j\le s+2t+2-i-j$.
Since $d_1\ge s+2t+2-i$, we have $j\ge2$. Thus $1\le j-1<i$.
Applying the induction hypothesis to the first $j-1$ terms and
using $d_\ell\le d_j$ for $j\le\ell\le i$, we obtain
\begin{equation}\label{eq:induction}
\begin{aligned}
 \sum_{\ell=1}^i d_\ell
 &\le (j-1)(s+2t+2-j)+(i-j+1)(s+2t+2-i-j)\\
 &=i(s+2t+1-i).
\end{aligned}
\end{equation}

Let $r$ be as in Lemma~\ref{lem:shiftedgraph}. We count the edges
intersecting $[r]$ by their smaller endpoint. All other edges are contained
in $[2\mu+1-r]\setminus[r]$, which has $2\mu+1-2r$ vertices.
Using \eqref{eq:prefix} for $r\ge1$ and the empty sum for $r=0$,
we obtain
\begin{equation}\label{eq:cut}
\begin{aligned}
 |G|&\le \sum_{j=1}^r(d_j-j)+\binom{2\mu+1-2r}2\\
 &\le r(s+2t)-\frac{3r^2-r}{2}+\binom{2\mu+1-2r}2 .
\end{aligned}
\end{equation}
The last expression is a quadratic in $r$ with leading coefficient
$1/2$. Hence it is at most the larger of its values at $r=0$ and
$r=\mu$. These are the two terms in \eqref{eq:Bcap}.
\end{proof}

Let $b_\mu$ denote the right side of \eqref{eq:Bcap} and let
$D=|\F_3\setminus\F|$. Taking $i=1$ in \eqref{eq:prefix}, we have $d_1\le s+2t<q$. Thus $\{1,q\}\notin G$ and
$(1,q,q+1)\notin\F$. Since $\F$ is shifted, the second smallest
vertex of every triple in $\F$ is less than $q$. In particular,
every member of $\F\setminus\F_3$ contains exactly one vertex
outside $[q]$. Replacing this vertex by $q+1$ shows that the other
two form an edge of $G$. Hence
\begin{equation}\label{eq:linear}
 |\F|=|\F_3|-D+|\F\setminus\F_3|
 \le|\F_3|-D+(n-q)b_\mu .
\end{equation}

We shall use the following two consequences of \eqref{eq:Bcap}.
\begin{equation}\label{eq:simple}
 b_\mu\le t(s+t),\qquad b_\mu\le\mu(s+2t-1).
\end{equation}
Indeed, both terms in \eqref{eq:Bcap} are increasing in $\mu$ for
$1\le\mu\le t$. At $\mu=t$ their values are $t(2t+1)$ and
$t(s+t)-t(t-1)/2$, respectively, both at most $t(s+t)$. The second
inequality follows from $2\mu+1\le s+2t-1$ and $(3\mu-1)/2\ge1$.

By \eqref{eq:linear}, it remains to give a lower bound on $D$.
The following lemma gives a sufficient bound independent of $n$.
Let
\begin{equation}\label{eq:d}
 d=\min\left\{\frac{s(s-1)}{2t},\
      \frac{s(s-1)(4s+3t-2)}{3(s+t)(s+t-1)}\right\}.
\end{equation}

\begin{lemma}\label{lem:cross}
If $D\ge d b_\mu$, then $|\F|\le\max\{|\F_1|,|\F_2|,|\F_3|\}$.
\end{lemma}
\begin{proof}
By \eqref{eq:linear}, $|\F|\le|\F_3|+(n-q-d)b_\mu$. If $n\le q+d$,
then $|\F|\le|\F_3|$. Suppose that $n\ge q+d$. We regard $|\F_1|=\binom n3-\binom{n-t}3$ and
$|\F_2|=\binom{s+t}3+(n-s-t)\binom{s+t}2$
as polynomials in $n$.

We first show that at $n=q+d$ at least one of these polynomials
is at least $|\F_3|$. If $d$ is the first term in \eqref{eq:d},
then $td=\binom s2$. Evaluating the first polynomial at $n=q+d$,
we obtain
\begin{equation}\label{eq:crossing}
 |\F_1|-|\F_3|=\binom s2
 \left(\frac{t+d}{2}-\frac{2s-1}{3}\right)\ge0.
\end{equation}
Indeed, $(t+d)/2\ge\sqrt{td}=\sqrt{s(s-1)/2}\ge(2s-1)/3$, where
the last inequality is equivalent to $(s-2)(s+1)\ge0$.
If $d$ is the second term in \eqref{eq:d}, then
$d\binom{s+t}2=(s+t)\binom s2+\binom s3$. The right side counts
the triples in $[q]$ with at most one vertex in $[s+t]$. Hence
$|\F_2|=|\F_3|$ at $n=q+d$.

For $n\ge q$, the derivatives of the two polynomials are
$t(n-1-t/2)$ and $\binom{s+t}2$, respectively. Both are at least
$t(s+t)$ since $t\le s-2$. By \eqref{eq:simple}, both are therefore
at least $b_\mu$. It follows that the polynomial which is at least
$|\F_3|$ at $q+d$ is at least $|\F_3|+(n-q-d)b_\mu$ for all
$n\ge q+d$. This proves the lemma.
\end{proof}

\Needspace{10\baselineskip}
\section{Counting missing triples}\label{sec:deletion}

We call a member of $\F_3\setminus\F$ a \emph{missing triple}.
For an integer $1\le x\le s-1$, let
\begin{equation}\label{eq:j}
 j=s+t+(s-x)+1-3(s-x)=2x+1-s+t.
\end{equation}
Suppose that $j\ge0$ and that $X\subseteq[q]$ consists of $j$
vertices covered by at most $x$ edges of $G$. If $s-x$ pairwise
disjoint triples of $\F\cap\F_3$ avoid $X$, then together with
these edges they cover at least $3(s-x)+j=s+t+(s-x)+1$ vertices.
This contradicts Lemma~\ref{lem:mixed} with $b=s-x$. Thus after
deleting $X$ the matching number is at most $s-x-1$.

To estimate $D$, we average over a family of such sets $X$ in
which each vertex of a fixed maximum matching of $G$ occurs
equally often. For real $x$, let
\begin{equation}\label{eq:polys}
\begin{aligned}
 H(x)&=\binom{2s-x}3,\qquad
 Q(x)=\binom{3s-1-2x}3-\binom{3s-1-3x}3,\\
 L(x)&=\min\{H(x),Q(x)\}.
\end{aligned}
\end{equation}

\begin{lemma}\label{lem:delete}
Let $1\le x\le s-1$ be an integer and let $j$ be given by \eqref{eq:j}.
If $0\le j<2\mu$, then for every $0\le\lambda\le j/(2\mu)$ we have
\begin{equation}\label{eq:single}
 L(x)\le (1-\lambda)D+\lambda\binom{q-2\mu}3.
\end{equation}
\end{lemma}
\begin{proof}
Let $M$ be a maximum matching in $G$ and let $V(M)$ denote the
union of its edges. Let $\mathcal X_j$ consist of all sets $X$
obtained by taking both endpoints of $\lfloor j/2\rfloor$ edges
of $M$ and, if $j$ is odd, one endpoint of a further edge of $M$.
Since $j<2\mu$, such a choice is always possible. For $j=0$ we
have $\mathcal X_0=\{\varnothing\}$.

Fix $X\in\mathcal X_j$. By construction, $|X|=j$ and $X$ is
covered by $\lceil j/2\rceil$ edges of $M$. Since $t\le s-2$,
\eqref{eq:j} gives $j\le2x-1$, so $\lceil j/2\rceil\le x$.
By the observation preceding the lemma,
$\nu((\F\cap\F_3)-X)\le s-x-1$. Let $N=q-j=3s-1-2x$ denote
the number of vertices in $[q]\setminus X$, and let $D(X)$ denote
the number of missing triples disjoint from $X$. Since
$N=3(s-x-1)+2+x$, we may apply Theorem~\ref{thm:emc} to
$(\F\cap\F_3)-X$. Subtracting the resulting upper bound from
$\binom N3$, we obtain
\begin{equation}\label{eq:residual}
 D(X)\ge\min\left\{\binom{N-(s-x-1)}3,\
                 \binom N3-\binom{3(s-x-1)+2}3\right\}=L(x).
\end{equation}

Fix $0\le\lambda\le j/(2\mu)$. We count pairs $(X,T)$ with
$X\in\mathcal X_j$ and $T$ a missing triple disjoint from $X$.
For each $X$ there are $D(X)$ choices of $T$. To count by $T$,
observe that permuting the edges of $M$ or interchanging the
endpoints of any one of them leaves $\mathcal X_j$ unchanged.
Thus all $2\mu$ vertices of $V(M)$ occur equally often. Since
each $X$ has size $j$, each vertex belongs to exactly
$j|\mathcal X_j|/(2\mu)$ members of $\mathcal X_j$.

For each missing triple $T$ intersecting $V(M)$, fix a vertex of
$T\cap V(M)$. Every $X$ paired with $T$ avoids this vertex, so
there are at most $(1-j/(2\mu))|\mathcal X_j|$ such sets $X$.
Since $\lambda\le j/(2\mu)$, the contribution of $T$ to the
average of $D(X)$ is at most $1-\lambda$. A missing triple
disjoint from $V(M)$ is paired with every $X$ and contributes
$1=(1-\lambda)+\lambda$. There are at most $\binom{q-2\mu}3$
such triples. Together with \eqref{eq:residual}, this gives
\begin{equation}\label{eq:sum}
 L(x)\le\frac{1}{|\mathcal X_j|}\sum_{X\in\mathcal X_j}D(X)
 \le (1-\lambda)D+\lambda\binom{q-2\mu}3.
\end{equation}
This proves \eqref{eq:single}.
\end{proof}

\Needspace{10\baselineskip}
\section{Proof of Theorem~\ref{thm:main}}\label{sec:proof}

\begin{proof}
The families $\F_1,\F_2,\F_3$ give the lower bound in
\eqref{eq:main}. By Section~\ref{sec:link}, we may assume
\eqref{eq:nontrivial} and $1\le\mu\le t$. In view of
Lemma~\ref{lem:cross}, it remains to prove $D\ge d b_\mu$.

To this end, we choose $x$ and $\lambda$ as in Lemma~\ref{lem:delete}
so that
\begin{equation}\label{eq:goal}
 L(x)\ge(1-\lambda)d b_\mu+\lambda\binom{q-2\mu}3.
\end{equation}
Indeed, the last terms in \eqref{eq:single} and \eqref{eq:goal}
cancel, giving $(1-\lambda)D\ge(1-\lambda)d b_\mu$.
Since $\lambda\le j/(2\mu)<1$, this implies the desired inequality.

We first choose $x$. Let $a=\lfloor(s-t)/2\rfloor$. For $x=a$,
\eqref{eq:j} gives $j=0$ if $s-t$ is odd and $j=1$ if $s-t$ is
even. Increasing $x$ by one increases $j$ by two. Thus the condition
$0\le j<2\mu$ is equivalent to
\begin{equation}\label{eq:choice}
 a\le x\le a+\mu-1.
\end{equation}
For $x=s/3$, the leading terms of $H(x)$ and $Q(x)$ are close,
namely $125s^3/162$ and $127s^3/162$, respectively.
Let $x_0=\lfloor(s+1)/3\rfloor$ be the integer nearest to $s/3$.
We choose $x=x_0$ if $x_0$ satisfies \eqref{eq:choice}. Otherwise,
we choose the endpoint of \eqref{eq:choice} nearest to $x_0$.

Our choice gives $1\le x\le(s-1)/2$, since both $a$ and $x_0$
lie in this interval. We shall use the following two bounds.
\begin{equation}\label{eq:basicHQ}
 \frac{H(x)}{s(s-1)}\ge\frac s2,\qquad
 \frac{Q(x)}{s(s-1)}\ge\frac34\min\{3x,s-1\}.
\end{equation}
Indeed, $H$ is decreasing and $H((s-1)/2)\ge s^2(s-1)/2$.
Since $Q''(x)=19x-15s+10<0$ on $[0,(s-1)/2]$, $Q$ is concave.
Its lower bound in \eqref{eq:basicHQ} is linear on either side of
$(s-1)/3$. Thus it suffices to use $Q(0)=0$ and
\begin{equation}\label{eq:Qends}
\begin{aligned}
 Q((s-1)/3)-3s(s-1)^2/4&=(s-1)(11s^2-31s+56)/324>0,\\
 Q((s-1)/2)-3s(s-1)^2/4&=(s-1)(s+1)(s+3)/48>0.
\end{aligned}
\end{equation}

\caseheading{1}{$x\ne x_0$.}
We take $\lambda=0$. By \eqref{eq:basicHQ}, it suffices to show
that $d b_\mu/(s(s-1))\le\min\{s/2,2x\}$.
If $x<x_0$, then $x=a+\mu-1\le(s-2)/3$.
By \eqref{eq:simple}, \eqref{eq:d} and $s-t-1\le2a$,
\begin{equation}\label{eq:small}
 \frac{d b_\mu}{s(s-1)}\le\frac{\mu(s+2t-1)}{2t}
 \le\frac{3\mu}{2}+\frac{\mu a}{t}
 \le\min\left\{\frac{3x}{2}+1,2x\right\}.
\end{equation}
For the last inequality, use $\mu a/t\le a$ for the first bound and
$\mu a/t=\mu(a-1)/t+\mu/t\le a-1+\mu/2$ for the second.
Here $a\ge1$, $\mu\le t$ and $t\ge2$. Now $3x/2+1\le s/2$.

If $x>x_0$, then $x=a>s/3$, so $t<s/3$. Using the other bounds
in \eqref{eq:simple} and \eqref{eq:d}, we obtain
\begin{equation}\label{eq:largea}
 \frac{d b_\mu}{s(s-1)}\le\frac{t(4s+3t-2)}{3(s+t-1)}
 \le\frac{3t}{2}<\frac{s}{2}<2x,
\end{equation}
where the second inequality follows from $s+3t\ge5$.

\caseheading{2}{$x=x_0$.}
Let $R_\lambda$ denote the right side of \eqref{eq:goal}.
By \eqref{eq:Bcap}, \eqref{eq:d} and $\mu\le t$,
\begin{equation}\label{eq:Tmu}
 \frac{d b_\mu}{s(s-1)}\le\frac{b_\mu}{2t}
 \le\max\left\{\mu+\frac12,\frac{2s+\mu+1}4\right\}.
\end{equation}
Indeed, after division by $2t$, the first term in \eqref{eq:Bcap}
is at most $\mu+1/2$ and the second is
$\mu+(\mu/t)(2s+1-3\mu)/4$, which lies between $\mu$ and
$(2s+\mu+1)/4$.

If $3\mu<2s-1$, take $\lambda=0$. Since $3\mu\le2s-2$, we have
$R_0/(s(s-1))\le(2s+\mu+1)/4\le(8s+1)/12$.

If $3\mu\ge2s-1$, the maximum in \eqref{eq:Tmu} equals $\mu+1/2$.
To bound $R_\lambda/(qs(s-1))$ by a function of $\lambda$ alone, we choose
\begin{equation}\label{eq:lambda}
 \lambda=\frac{2\mu+1}{2q},\qquad\text{so that}\qquad
 \mu+\frac12=q\lambda,\quad q-2\mu-1=q(1-2\lambda).
\end{equation}
We have $0<\lambda<1/3$ since $q\ge2s+\mu$ and $\mu\le s-2$.
Also $x_0\ge(s-1)/3$ gives $j\ge\mu-(s-1)/3$. Hence
\begin{equation}\label{eq:lambdaOK}
\begin{aligned}
 3q(j-2\mu\lambda)
 &\ge (2s+\mu)(3\mu-s+1)-3\mu(2\mu+1)\\
 &=(s-\mu)(3\mu-2s+2)\ge0.
\end{aligned}
\end{equation}
Thus $\lambda$ is admissible in Lemma~\ref{lem:delete}.
By \eqref{eq:lambda}, $6\binom{q-2\mu}3\le(q-2\mu-1)^3=q^3(1-2\lambda)^3$.
Using \eqref{eq:Tmu} and $q^2\le(3s-2)^2\le9s(s-1)$, we obtain
\begin{equation}\label{eq:positive}
\begin{aligned}
 \frac{R_\lambda}{q s(s-1)}
 \le \lambda(1-\lambda)+\frac32\lambda(1-2\lambda)^3
 =\frac{4+\lambda}{18}
   -\frac29(1-2\lambda)(1-3\lambda)^3
 \le\frac{4+\lambda}{18}.
\end{aligned}
\end{equation}
Consequently $R_\lambda/(s(s-1))\le
(4q+\mu+1/2)/18\le(26s-19)/36$.

\Needspace{8\baselineskip}
For $s\ge11$, both bounds for $R_\lambda/(s(s-1))$ are at most
$(26s-19)/36$. Since $x_0\ge(s-1)/3$, \eqref{eq:basicHQ} gives
$Q(x_0)/(s(s-1))\ge3(s-1)/4\ge(26s-19)/36$.
Since $x_0\le(s+1)/3$ and $(5s-1)(5s-4)=25s(s-1)+4$, we also have
\begin{equation}\label{eq:Hcentral}
 \frac{H(x_0)}{s(s-1)}\ge\frac{H((s+1)/3)}{s(s-1)}
 =\frac{5s-7}{162}\left(25+\frac4{s(s-1)}\right)
 \ge\frac{26s-19}{36}.
\end{equation}
For $s\ge12$, the last inequality follows from $16s\ge179$ even
if we omit $4/(s(s-1))$. For $s=11$, it holds since
$H(4)=816>110\cdot89/12$. This proves \eqref{eq:goal} for $s\ge11$.

For $s=6,9,10$, the bounds above give
\[
 \frac{R_\lambda}{s(s-1)}\le
 \max\left\{\frac{2s+\lfloor(2s-2)/3\rfloor+1}4,
               \frac{26s-19}{36}\right\}\le\frac{L(x_0)}{s(s-1)}.
\]
Indeed, the maximum equals $4,6,27/4$, respectively, and the
corresponding values of $L(x_0)$ are $120,455,631$.

It remains to consider $s\in\{4,5,7,8\}$. For $s=7,8$ we take
$\lambda=0$ when $\mu\le4$. If $\mu\le3$, then \eqref{eq:Tmu} gives
$R_0/(s(s-1))\le(s+2)/2$. If $\mu=4$ and $t\ge5$, then
\eqref{eq:Bcap} gives $R_0/(s(s-1))\le b_4/(2t)=4+(2s-11)/t$.
Both bounds are at most $L(x_0)/(s(s-1))$, which equals
$196/42$ for $s=7$ and $286/56$ for $s=8$.
For $s=7$ and $\mu=5$, the bound $(26s-19)/36$ suffices.

Table~\ref{tab:small} gives $\lceil R_\lambda\rceil$ for the
remaining pairs $(t,\mu)$, with $\lambda$ as indicated.
Note that for $s=5$ we have $a=1$ and $x_0=2$, so
\eqref{eq:choice} implies $\mu\ge2$ in Case~2.

\begin{table}[H]
\caption{The remaining values of $\lceil R_\lambda\rceil$.}
\label{tab:small}
\centering\smallskip
\renewcommand{\arraystretch}{1.16}
\begin{tabular}{@{}rr cc cc@{}}
\toprule
 & & \multicolumn{2}{c}{$\lambda=0$} & \multicolumn{2}{c@{}}{$\lambda=j/(2\mu)$}\\
\cmidrule(lr){3-4}\cmidrule(l){5-6}
$s$ & $L(x_0)$ & $(t,\mu)$ & Bound & $(t,\mu)$ & Bound\\
\midrule
4 & 28  & $(2,1)$ & $19$ & $(2,2)$ & $27$\\
5 & 56  & $(2,2),(3,2)$ & $50,55$ & $(3,3)$ & $52$\\
7 & 196 & $(4,4)$ & $184$ & --- & ---\\
8 & 286 & $(4,4)$ & $250$ & $(5,5),(6,5),(6,6)$ & $244,262,263$\\
\bottomrule
\end{tabular}
\end{table}
For example, when $(s,t,\mu)=(4,2,2)$, we have $x_0=j=1$,
$d=8/3$ and $b_2=11$. Thus $\lambda=1/4$ gives
$R_{1/4}=(3/4)(88/3)+(1/4)\binom63=27$.
Each bound in the table is at most the corresponding value
of $L(x_0)$. This completes the proof of Theorem~\ref{thm:main}.
\end{proof}

\paragraph{Declaration on the use of AI.}
The authors used ChatGPT for mathematical discussions and manuscript drafting. They verified the proofs and take full responsibility for the content of the paper.


\begin{thebibliography}{99}
\setstretch{1}\footnotesize
\setlength{\itemsep}{.22em}
\bibitem{AK}
R. Ahlswede and L. H. Khachatrian,
The complete intersection theorem for systems of finite sets,
\emph{European J. Combin.} \textbf{18} (1997), 125--136.
\href{https://doi.org/10.1006/eujc.1995.0092}{doi:10.1006/eujc.1995.0092}.


\bibitem{AFHRRS}
N. Alon, P. Frankl, H. Huang, V. R\"odl, A. Ruci\'nski and B. Sudakov,
Large matchings in uniform hypergraphs and the conjectures of \Erdos{} and Samuels,
\emph{J. Combin. Theory Ser. A} \textbf{119} (2012), 1200--1215.
\href{https://doi.org/10.1016/j.jcta.2012.02.004}{doi:10.1016/j.jcta.2012.02.004}.

\bibitem{BDE}
B. Bollob\'as, D. E. Daykin and P. \Erdos,
Sets of independent edges of a hypergraph,
\emph{Quart. J. Math. Oxford Ser.} (2) \textbf{27} (1976), 25--32.
\href{https://doi.org/10.1093/qmath/27.1.25}{doi:10.1093/qmath/27.1.25}.

\bibitem{CSW}
C. Chi, S. Sun and Y. Wang,
A proof of the \Erdos{} matching conjecture for large matchings via sharp tail
probability for sums of i.i.d.\ nonnegative random variables,
preprint (2026).
\href{https://arxiv.org/abs/2610.16203}{arXiv:2610.16203}.

\bibitem{E}
P. \Erdos,
\href{https://www.renyi.hu/~p_erdos/1965-01.pdf}{A problem on independent $r$-tuples},
\emph{Ann. Univ. Sci. Budapest. E\"otv\"os Sect. Math.}
\textbf{8} (1965), 93--95.

\bibitem{EG}
P. \Erdos{} and T. Gallai,
On maximal paths and circuits of graphs,
\emph{Acta Math. Acad. Sci. Hungar.} \textbf{10} (1959), 337--356.
\href{https://doi.org/10.1007/BF02024498}{doi:10.1007/BF02024498}.

\bibitem{EKR}
P. \Erdos, C. Ko and R. Rado,
Intersection theorems for systems of finite sets,
\emph{Quart. J. Math. Oxford Ser.} (2) \textbf{12} (1961), 313--320.
\href{https://doi.org/10.1093/qmath/12.1.313}{doi:10.1093/qmath/12.1.313}.

\bibitem{F87}
P. Frankl,
\href{https://www.renyi.hu/~pfrankl/1987-4.pdf}{The shifting technique in extremal set theory},
in \emph{Surveys in Combinatorics 1987},
London Math. Soc. Lecture Note Ser. \textbf{123},
Cambridge University Press, Cambridge, 1987, 81--110.

\bibitem{F13}
P. Frankl,
Improved bounds for \Erdos' matching conjecture,
\emph{J. Combin. Theory Ser. A} \textbf{120} (2013), 1068--1072.
\href{https://doi.org/10.1016/j.jcta.2013.01.008}{doi:10.1016/j.jcta.2013.01.008}.

\bibitem{Frankl}
P. Frankl,
On the maximum number of edges in a hypergraph with given matching number,
\emph{Discrete Appl. Math.} \textbf{216} (2017), 562--581.
\href{https://doi.org/10.1016/j.dam.2016.08.003}{doi:10.1016/j.dam.2016.08.003}.

\bibitem{F17}
P. Frankl,
Proof of the \Erdos{} matching conjecture in a new range,
\emph{Israel J. Math.} \textbf{222} (2017), 421--430.
\href{https://doi.org/10.1007/s11856-017-1595-7}{doi:10.1007/s11856-017-1595-7}.

\bibitem{FK}
P. Frankl and A. Kupavskii,
Beyond the \Erdos{} matching conjecture,
\emph{European J. Combin.} \textbf{95} (2021), 103338.
\href{https://doi.org/10.1016/j.ejc.2021.103338}{doi:10.1016/j.ejc.2021.103338}.

\bibitem{FKM}
P. Frankl and A. Kupavskii,
The \Erdos{} matching conjecture and concentration inequalities,
\emph{J. Combin. Theory Ser. B} \textbf{157} (2022), 366--400.
\href{https://doi.org/10.1016/j.jctb.2022.08.002}{doi:10.1016/j.jctb.2022.08.002}.

\bibitem{FLMW}
P. Frankl, H. Lu, J. Ma and Y. Wu,
Towards the \Erdos{} matching conjecture for $4$-uniform hypergraphs:
stability and applications,
\emph{Mathematika} \textbf{72} (2026), e70133.
\href{https://doi.org/10.1112/mtk.70133}{doi:10.1112/mtk.70133}.

\bibitem{FLM}
P. Frankl, T. \L uczak and K. Mieczkowska,
On matchings in hypergraphs,
\emph{Electron. J. Combin.} \textbf{19} (2012), no.~2, \#P42.
\href{https://doi.org/10.37236/2176}{doi:10.37236/2176}.

\bibitem{FRR}
P. Frankl, V. R\"odl and A. Ruci\'nski,
On the maximum number of edges in a triple system not containing a disjoint
family of a given size,
\emph{Combin. Probab. Comput.} \textbf{21} (2012), 141--148.
\href{https://doi.org/10.1017/S0963548311000496}{doi:10.1017/S0963548311000496}.

\bibitem{FRRshort}
P. Frankl, V. R\"odl and A. Ruci\'nski,
A short proof of \Erdos' conjecture for triple systems,
\emph{Acta Math. Hungar.} \textbf{151} (2017), 495--509.
\href{https://doi.org/10.1007/s10474-017-0692-8}{doi:10.1007/s10474-017-0692-8}.

\bibitem{FW}
P. Frankl and J. Wang,
On $r$-wise $t$-intersecting uniform families,
\emph{Combinatorica} \textbf{45} (2025), Paper No.~44.
\href{https://doi.org/10.1007/s00493-025-00166-y}{doi:10.1007/s00493-025-00166-y}.

\bibitem{HLS}
H. Huang, P.-S. Loh and B. Sudakov,
The size of a hypergraph and its matching number,
\emph{Combin. Probab. Comput.} \textbf{21} (2012), 442--450.
\href{https://doi.org/10.1017/S096354831100068X}{doi:10.1017/S096354831100068X}.

\bibitem{IK}
E. Iarovikova, M. Koshelev, A. Kupavskii, F. Noskov, Y. Shubin,
G. Sokolov, N. Terekhov and A. Tian,
The \Erdos{} matching conjecture for large $n$,
preprint (2026).
\href{https://arxiv.org/abs/2612.23446}{arXiv:2612.23446}.

\bibitem{K68}
D. J. Kleitman,
Maximal number of subsets of a finite set no $k$ of which are pairwise disjoint,
\emph{J. Combin. Theory} \textbf{5} (1968), 157--163.
\href{https://doi.org/10.1016/S0021-9800(68)80050-X}{doi:10.1016/S0021-9800(68)80050-X}.

\bibitem{KK}
D. Kolupaev and A. Kupavskii,
\Erdos{} matching conjecture for almost perfect matchings,
\emph{Discrete Math.} \textbf{346} (2023), 113304.
\href{https://doi.org/10.1016/j.disc.2022.113304}{doi:10.1016/j.disc.2022.113304}.

\bibitem{LZ}
H. Lu and X. Zhang,
A proof of Frankl--Kupavskii's conjecture on edge-union condition,
\emph{J. Graph Theory} \textbf{106} (2024), 198--208.
\href{https://doi.org/10.1002/jgt.23073}{doi:10.1002/jgt.23073}.

\bibitem{LM}
T. \L uczak and K. Mieczkowska,
On \Erdos' extremal problem on matchings in hypergraphs,
\emph{J. Combin. Theory Ser. A} \textbf{124} (2014), 178--194.
\href{https://doi.org/10.1016/j.jcta.2014.01.003}{doi:10.1016/j.jcta.2014.01.003}.

\bibitem{XZ}
Q. Xiang and H. Zou,
On the maximum size of $3$-uniform $U(s,q)$ families (in Chinese),
\emph{Sci. Sin. Math.} \textbf{53} (2023), 369--380.
\href{https://doi.org/10.1360/SSM-2022-0047}{doi:10.1360/SSM-2022-0047}.
\end{thebibliography}
\end{document}